\documentclass{amsart}
\usepackage{amsmath,amssymb,amsthm,mathabx,mathtools}
\usepackage{mathrsfs}
\usepackage[all]{xy}
\usepackage{graphicx}
\usepackage{thmtools}

\theoremstyle{plain}
\newtheorem{thm}{Theorem}[section]
\newtheorem{lem}[thm]{Lemma}
\newtheorem{cor}[thm]{Corollary}
\newtheorem{prop}[thm]{Proposition}
\theoremstyle{definition}
\newtheorem{dfn}[thm]{Definition}
\newtheorem{ex}[thm]{Example}
\newtheorem{rem}[thm]{Remark}

\title{Categories of matrix factorizations for $(-1)$-shifted potentials}
\author[A. Sheshmani]{Artan Sheshmani}
\address{Artan Sheshmani}
\address{Beijing Institute of Mathematical Sciences and Applications, A6, Room 205
No. 544, Hefangkou Village, Huaibei Town, Huairou District, Beijing 101408,
China}
\address{Massachusetts Institute of Technology (MIT), IAiFi Institute, 182 Memorial Drive, Cambridge, MA 02139, USA}
\address{National Research University, Higher School of Economics, Russian Federation, Laboratory of Mirror Symmetry, NRU HSE, 6 Usacheva Street, Moscow, Russia, 119048}
\email{artan@mit.edu}
\author[A. Toledo]{Angel Toledo}
\address{Angel Toledo}
\address{Beijing Institute of Mathematical Sciences and Applications \\ Hefangkou Village, Huaibei Town, Huairou District, Beijing 101408, China}
\email{angeltoledo@gmail.com}
\author[S.-T. Yau]{Shing-Tung Yau}
\address{Shing-Tung Yau}
\address{Yau Mathematical Sciences Center, Tsinghua University, Haidian District, Beijing, China}
\email{styau@tsinghua.edu.cn}
\date{}
\keywords{Matrix factorizations, singularity category, derived categories, shifted potentials, Orlov's equivalence}
\subjclass[2020]{Primary 14F08; Secondary 14A30, 14B05, 18G80, 13D09}

\newcommand{\Ac}{\mathscr{A}c}
\newcommand{\C}{\mathscr{C}}
\newcommand{\D}{\mathscr{D}}
\newcommand{\Q}{\mathscr{Q}}

\newcommand{\sP}{\mathscr{P}}
\newcommand{\N}{\mathscr{N}}

\newcommand{\T}{\mathscr{T}}
\newcommand{\M}{\mathscr{M}}

\newcommand{\Loc}{\mathrm{Loc}}
\newcommand{\thk}{\mathrm{thick}}
\newcommand{\Mod}{\mathrm{Mod}}
\newcommand{\Der}[1][A]{\mathrm{D}(#1)}
\newcommand{\Db}[1][A]{\mathrm{D}^{b}(#1)}
\newcommand{\cok}{\mathrm{CK}}
\newcommand{\Hom}{\mathrm{Hom}}
\newcommand{\dTe}{\otimes^{\mathbb{L}}}
\newcommand{\Perf}[1][X]{\mathrm{Perf}(#1)}
\newcommand{\Ddg}[1][A]{\mathrm{D}_{\mathrm{dg}}(#1)}
\newcommand{\Perfdg}[1][A]{\mathrm{Perf}_{\mathrm{dg}}(#1)}

\newcommand{\Sing}[1][X]{\mathrm{Sing}(#1)}
\newcommand{\Spec}[1][X]{\mathrm{Spec}(#1)}
\newcommand{\RHom}{\mathbb{R}\mathrm{Hom}}

\newcommand{\MF}[2]{\mathrm{MF}(#1,#2)}

\newcommand{\afp}{\mathbb{A}^{1}}

\newcommand{\mr}[1]{\mathrm{#1}}
\newcommand{\sslash}{\mathbin{/\mkern-6mu/}}

\numberwithin{equation}{section}
\usepackage{geometry}
\usepackage[pagewise]{lineno}
\usepackage[backref=page, bookmarks=false, hidelinks]{hyperref}
\hypersetup{
   pdfauthor={Artan Sheshmani, Angel Toledo, Shing-Tung Yau},
   pdftitle={Categories of matrix factorizations for (-1)-shifted potentials},
   colorlinks=true,
   citecolor=blue,
   linkcolor=black,
}
\renewcommand*{\backref}[1]{}
\renewcommand*{\backrefalt}[4]{%
  \ifcase #1 \or (cited on p.~#2)\else (cited on pp.~#2)\fi}

\begin{document}
\begin{abstract}
    We construct a derived dg-category of matrix factorizations associated to an affine derived scheme $\Spec[A]$ and a cohomology class $f\in H^{-1}(A)$. We then prove an equivalence between a quotient of this dg-category and the affine singularity category of Toën--Vezzosi, in the style of Orlov's theorem relating matrix factorizations and singularity categories for classical affine Landau--Ginzburg models.
\end{abstract}
\maketitle
\section{Introduction}
Categories of matrix factorizations associated to affine Landau--Ginzburg (LG) models $(X,W)$ have been studied since the work of Eisenbud \cite{eisenbud1980homological} in the 1980s, in the context of the singularity theory of hypersurfaces in regular local rings. To be precise, if $R$ is a commutative regular local ring and $W\in R$ is a non-zero divisor, Eisenbud considers the hypersurface $\Spec[R/(W)]$ and shows that for any finitely generated $R/(W)$-module $M$ and any resolution $P^{\bullet}\overset{\simeq}{\longrightarrow} M$ by finitely generated projective $R/(W)$-modules, the kernel $M_{n}$ of $P^{-n}\to P^{-n+1}$ has, for $n$ sufficiently large, projective dimension at most $1$ as an $R$-module.

We thus obtain a short exact sequence
\[ 0\to E\overset{d}{\longrightarrow} F\to M_{n} \to 0 \]
of $R$-modules, with $E,F$ finitely generated projective.

As multiplication by $W$ is zero on the $R/(W)$-module $M_{n}$, the endomorphism of this resolution given by multiplication by $W$ is null-homotopic, that is, there is a homotopy $h$:
\[ \xymatrix{0  \ar[r] & E \ar[d]_{W\cdot } \ar[r]^{d} & F \ar@{-->}[dl]^{h} \ar[d]^{W\cdot }\ar[r] & M_{n}\ar[r] \ar[d]^{W\cdot } & 0 \\ 0 \ar[r] & E \ar[r] & F \ar[r] & M_{n} \ar[r] & 0. } \]
We call a tuple $(E,F,d,h)$ consisting of finitely generated projective $R$-modules $E,F$ with maps $d:E\to F$ and $h:F\to E$ such that
\[ hd=W\,\mr{Id}_{E}, \qquad dh=W\,\mr{Id}_{F} \]
a matrix factorization of $(R,W)$.

It is possible to assemble all such objects into a stable $R$-linear $(\infty,1)$-category $\MF{R}{W}$ with associated triangulated category $h\MF{R}{W}$.

In \cite{orlov2004} (see also \cite{orlov}), Orlov shows that this triangulated category is equivalent to the relative singularity category $\Sing[R,W]:=\Db[W^{-1}(0)]/\Perf[W^{-1}(0)]$, that is,
\[ h\MF{R}{W} \simeq \Sing[R,W]. \]
The characteristic property of $\Sing[R,W]$ is that this category vanishes if and only if $W^{-1}(0)$ is regular, and so we understand the category of matrix factorizations (and, by Orlov's equivalence, the singularity category as well) as a categorical invariant measuring the singularities of the zero fiber of $W:\Spec[R]\to \afp$.

These categories and this equivalence have been studied and vastly generalized in different contexts and directions (see for example \cite{hirano,preygel,efimov,pippi2019structure,hhr} for a number of extensions and fundamental associated results).

Recently, categories of matrix factorizations have been of great interest in the theory of shifted symplectic derived algebraic geometry.

Concretely, by the main results of Pantev--Toën--Vaquié--Vezzosi \cite{ptvv}, Brav--Bussi--Joyce \cite{joyce1} and Ben-Bassat--Brav--Bussi--Joyce \cite{joyce2}, if $X$ is a derived Deligne--Mumford stack equipped with a $(-1)$-shifted symplectic structure, then locally this structure is given by the derived critical locus of a potential function $f:U\to \afp$ on a smooth scheme $U$, that is, by the homotopy pullback
\[ \xymatrix{ \mr{dCrit}(f) \ar[r] \ar[d] & U \ar[d]^{df} \\ U \ar[r]^{0} & \mathbb{T}^{\ast}U. } \]
Analogous descriptions exist for other negative shifts under additional hypotheses.

One can see that the homological algebra associated to the singularity theory of a potential $f:U\to \afp$ reflects local information about these $(-1)$-shifted symplectic derived structures.

For a version of Orlov's equivalence in great generality, see \cite{blanc2018motivic}, where the equivalence is extended to relative LG models $(X/S,W)$ where $X$ is a scheme with the resolution property, separated over $S:=\Spec[R]$ for $R$ a regular local commutative ring, and $W:X\to \afp_{S}$ is a non-zero divisor potential. There the equivalence is realized as an equivalence of lax symmetric monoidal functors
\[ \mr{MF},\mr{Sing} : \mr{LG}_{S}^{\mr{op}} \to \mr{Cat}_{R}^{\mr{perf}}, \]
where $\mr{Cat}_{R}^{\mr{perf}}$ denotes the $\infty$-category of idempotent complete stable $R$-linear $(\infty,1)$-categories.

The goal of this work is to extend this correspondence in order to be able to associate analogous interesting categorical invariants to $(-2)$-shifted symplectic derived schemes.

Indeed, an interesting class of $(-2)$-shifted symplectic derived schemes arises from derived critical loci of pairs $(U,f)$ where now $U$ is a derived affine scheme, and $f:U\to \afp[-1]$ is a shifted potential.

The first immediate obstacle we face is that the category of matrix factorizations associated to such data has not been worked out in the literature.

Note that naive smoothness is too strong in the world of derived schemes, as every smooth derived scheme is automatically classical, rendering the concept void for our purposes. Instead one has to work with quasi-smoothness, a more appropriate notion closely related to local complete intersection morphisms.

This impedes a straightforward generalization of the singularity category. Nonetheless, a candidate for such a category, measuring the quasi-smoothness of maps, is presented in \cite{toenvezzosi} and will be one of the objects under consideration in this paper. As for matrix factorizations, we will present a model for such a category following the definition in the classical case.

In this work we prove a version of Orlov's equivalence between the singularity category of Toën--Vezzosi and our construction of a derived category of matrix factorizations associated to shifted potentials $f:\Spec[A]\to \afp[-1]$.

\medskip
This paper is organized as follows.

In Section \ref{sec:shiftedpotentials} we define the basic objects under consideration; namely, we explain what an affine LG model should be for shifted potentials, and we explain some of the differences between the constructions in the classical case and the correct derived notions to consider.

Concretely, an affine $(-1)$-LG model consists of a derived affine scheme $\Spec[A]$ and a cohomology class $f\in H^{-1}(A)$.

In the classical theory, a second equivalence, going back to Eisenbud \cite{eisenbud1980homological} and Buchweitz \cite{buchweitz}, relates matrix factorizations and the stable category of maximal Cohen--Macaulay modules over the hypersurfaces considered by Eisenbud. We show in Lemma \ref{lem:nodbisa} that constructing an analogous category from a shifted potential presents some technical difficulties. The goal of that section and of this result is to show that our context comes with genuinely different behavior from the classical theory.

We dedicate Section \ref{sec:shiftedmatrix} to the bulk of our work. First, we define a naive dg-category of matrix factorizations $\MF{A}{f}$ associated to an affine LG model $(\Spec[A],f)$. We show that this dg-category is not in general pretriangulated (Remark \ref{rem:nocones}), and this leads us to consider the derived dg-category $\Ddg[\MF{A}{f}]$ as a natural extension of our definition.

Next, we describe a 2-periodization functor from $\Db[A]$ to the derived category of 2-periodic complexes over $\mathbb{C}$, and with it we introduce the notion of $f$-acyclic objects of $\MF{A}{f}$ (Definition \ref{dfn:cok}).

This is a key notion for our work, as the class of such objects reflects the quasi-smoothness of the map induced by the class $f$. Indeed, we present a notion of $(-1)$-regular potentials in Definition \ref{dfn:regular}, in analogy with the notion of a regular element in classical commutative algebra, and in Theorem \ref{thm:perfacyclic} we prove that, under the hypothesis of $(-1)$-regularity, the thick closure $\thk(h_{\Ac_{f}})$ of the class of $f$-acyclic objects in $\Ddg[\MF{A}{f}]$ coincides with its subcategory of compact objects $\Perfdg[\MF{A}{f}]$.

In Subsection \ref{subsec:shiftesing} we recall the singularity category $\Sing[A,f]$ of \cite{toenvezzosi} associated to an affine $(-1)$-LG model, as well as its characteristic property (Proposition \ref{prop:supportsing}), which establishes the vanishing of this category whenever the map induced by $f$ is quasi-smooth.

Finally, in Subsection \ref{sec:main}, with both our categories of interest defined, we proceed to their comparison. First, in Proposition \ref{prop:comparison} we construct a functor
 \[ \xymatrix{ \frac{\Perfdg[\MF{A}{f}]}{\thk(h_{\Ac_{f}})} \ar[rr]^{\bar{K}(\_)} & &  \Sing[A,f]. }  \]
Then, in Theorem \ref{thm:orlov} and Corollary \ref{cor:main}, we prove our main theorem by showing that the functor $\tilde{K}$ inducing $\bar{K}$ gives rise to an equivalence
\[ \xymatrix{ \frac{\Ddg[\MF{A}{f}]}{\Loc(h_{\Ac_{f}})} \ar[r]^{\simeq}_{\tilde{K}} & \frac{\Ddg[A]}{\Loc(\Perf[A,f])} } \]
and, when passing to compact objects, we obtain an equivalence
\[ \xymatrix{ \Big(\frac{\Perfdg[\MF{A}{f}]}{\thk(h_{\Ac_{f}})}\Big)^{\sharp} \ar[rr]^{\bar{K}(\_)^{\sharp}}_{\simeq} & &  \Sing[A,f]. }  \]
The strategy we follow relies on a careful analysis of the derived category of matrix factorizations embedded in a more general category of diagrams, in which, by the work of Keller in \cite{kellercy}, it is possible to perform direct calculations by means of cofibrant resolutions of factorizations.

\medskip
Throughout this paper we always work over $k=\mathbb{C}$. We use cohomological grading: our differentials raise degree, and so $M[m]^{n}$ is notation for $M^{m+n}$.

We work in the language of $\infty$-categories as developed in \cite{lurie}, and in particular we work with stable $k$-linear $(\infty,1)$-categories as our main objects. Nonetheless, we freely use the equivalence between stable $k$-linear $(\infty,1)$-categories and pretriangulated $k$-linear dg-categories \cite{cohn2013differential}. By this we mean that we make use of specific models in the language of dg-categories and we make no notational distinction between a pretriangulated dg-category and its corresponding stable $k$-linear $(\infty,1)$-category.

Given a dg-category $\C$ we denote by $h\C$, or by $H^{0}\C$, its homotopy category, and we write $\Hom_{\C}(X,Y)$ for the morphism complex between two objects $X,Y\in \C$, regarded as an object of $\Der[k]$. When necessary we write $\RHom_{\C}(X,Y)$ for the derived mapping complex in $\Der[k]$.

Derived affine schemes are modeled by commutative dg-algebras (cdgas) which are cohomologically bounded and concentrated in non-positive degrees, and we work in the $(\infty,1)$-category of derived (affine) schemes.

For a cdga $A$ we write $\Ddg[A]$ for its dg-category of dg-modules, and $\Perfdg[A]$ for its dg-subcategory of perfect objects. Similarly we write $\Db[A]$ for the derived category of cohomologically bounded $A$-modules. We also write $\Der[A]$ and $\Perf[A]$ for the stable $(\infty,1)$-categories corresponding to $\Ddg[A]$ and $\Perfdg[A]$ and, in accordance with the convention above, we use both notations interchangeably. We implicitly assume we are working with a model with cofibrant representatives.

We refer to \cite{ptvv,cptvv,pridham1,pridham2,toda,joyce1,joyce2,efimov} for further discussion of shifted symplectic structures in derived algebraic geometry and their relationship with categories of matrix factorizations.
\subsection*{Acknowledgements}
The second author would like to express his gratitude to Artan Sheshmani for presenting this project to him. He would also like to thank Adeel Khan, Jacob Kryczka, Aimeric Malter, Tony Pantev, and Slava Pimenov for interesting and helpful discussions on this subject, and especially Bertrand Toën for providing very illuminating ideas that were essential in the resolution of this problem. The first author acknowledges support by grants from Beijing Institute of Mathematical Sciences and Applications (BIMSA), the Beijing NSF BJNSF-IS24005, and the China National Science Foundation (NSFC) NSFC-RFIS program W2432008. He would also like to thank China’s National Program of Overseas High Level Talent for generous support. Finally, he would like to thank the NSF AI Institute for Artificial Intelligence and Fundamental Interactions at Massachusetts Institute of Technology (MIT) which is funded by the US NSF grant under Cooperative Agreement PHY-2019786.
\subsection*{Declaration of AI use}
The project was started in early 2025 and saw a number of shifts in focus during this time. AI models were utilized in substantial ways for literature review, computation of small examples, proofreading, to fill gaps in some arguments as well as in checking for notation consistency and to check for any potential mistakes. A version of this article containing the exposition and all mathematical content was produced in whole by the authors. The document presented here was produced by an AI model based on this first version, and none of the changes were of mathematical substance and consist in typesetting, small changes in phrasing, and the addition of two relevant references.

Concretely, during literature review AI suggested to look at \cite{schmidtt} for a notion of regularity utilized in supergeometry which the authors had previously overlooked, and which cemented the notion of $(-1)$-regularity presented here. Through computing several examples with AI we arrived at Lemma \ref{lem:nodbisa}, which resulted in switching from the focus at the time of finding an equivalence in the style of Buchweitz, to proving the equivalence directly between matrix factorizations and the singularity category.

The main strategy we followed is due to the authors. Although informed by the use of AI models, it comes directly from the ideas of several works cited in this article. In particular the ideas presented in \cite{toenvezzosi} and \cite{blanc2018motivic} were the main guidelines during this process.
\section{Shifted potentials}\label{sec:shiftedpotentials}
As anticipated in the introduction, our interest lies in understanding analogues of categories of matrix factorizations associated to derived versions of LG models. Recall that an LG model consists of a pair $(X,f)$ where $X$ is an algebraic variety or scheme, and $f:X\to \afp$ is a map.

We present a version of these LG models adapted to derived algebraic geometric contexts. Concretely, the following is the basic definition of interest throughout this paper.
\begin{dfn}\label{dfn:LGmodel}
    An \emph{affine $(-1)$-LG model} consists of a pair $(X,f)$ where $X=\Spec[A]$ is an affine derived scheme, and $f\in H^{-1}(A)$.
\end{dfn}
As we are only dealing with the $(-1)$-shifted case, we will refer to affine $(-1)$-LG models simply as affine LG models.

In the following, we will write $f$ for the cohomology class in $H^{-1}(A)$, while we will use $f_{0}$ for an arbitrary representative of $f$ in $Z^{-1}(A)$.

To any such affine LG model $(\Spec[A],f)$ we can associate a derived quotient.
\begin{dfn}\label{dfn:derivedquot}
    Let $(\Spec[A],f)$ be an affine LG model. We write $A\sslash f$ for the cdga
    \[ A\dTe_{\mathbb{C}[\epsilon_{-1}]}\mathbb{C}, \]
    where $\mathbb{C}[\epsilon_{-1}]$ is the cdga with closed generator $\epsilon_{-1}$ in degree $-1$, acting on $A$ via multiplication by $f_{0}$ and on $\mathbb{C}$ by zero.
\end{dfn}
In this paper we will work with the following explicit model for $A\sslash f$:
\[ A\sslash f \simeq A[u], \]
where $|u|=-2$ and $du= f_{0}$.

As an illustration let us present a basic explicit example.

\begin{ex}\label{ex:quot1}
Let $A$ be the complex cdga generated by $f,g$ with $|f|=-1$, $|g|=-2$ and relations $fg=0$, $g^{2}=0$. The underlying complex looks like
\[ \dots \to 0 \to \mathbb{C}g\to \mathbb{C}f\to \mathbb{C} \to 0 \to \dots  \]
where $d=0$ in every degree.

The quotient $A\sslash f$ is the cdga $A[u]$ with $|u|=-2$ and $d(u)=f$. Now the underlying complex looks like
\[ \dots \to \mathbb{C}u^2\oplus \mathbb{C}ug \to \mathbb{C}uf \to \mathbb{C}u\oplus \mathbb{C}g \to \mathbb{C}f\to \mathbb{C} \to 0 \to \dots \]
Here the differential becomes $d(u^{n}f)=0$, $d(u^n)=nfu^{n-1}$, and $d(u^ng)=0$. Therefore the class of $u^{n}g$ is non-trivial in cohomology for all $n\geq 0$.

In other words, the derived quotient $A\sslash f$ has non-trivial cohomology in all even non-positive degrees.
\end{ex}
This example exhibits a behavior in the $(-1)$-shifted case that differs from the classical situation. To be more explicit, we have the following.
\begin{rem}
Let $\Spec[A]$ be an affine derived scheme with bounded cohomology and take $x\in Z^{0}A$. There exists a triangle in $\Db[A]$
\[ A\overset{ x\cdot }{\longrightarrow} A\to K_{x}, \]
where $K_{x}$ denotes the mapping cone of the multiplication map $ x\cdot $. The underlying graded $A$-module of $K_{x}$ is isomorphic to $A\oplus A[1]$.

This means that, since $A$ has bounded cohomology, the cone $K_{x}$ is also of bounded cohomology.

On the other hand, as we saw in the previous example, if $|f_{0}|=-1$ it is possible for $A\sslash f$ to have non-trivial cohomology in arbitrarily negative degrees, and therefore the underlying module structure of $A\sslash f$ does not fit in a distinguished triangle
\[ A[1]\overset{f_{0} \cdot}{\longrightarrow} A \to A\sslash f. \]
In other words, we make a distinction between the mapping cone of $A[1]\overset{f_{0}\cdot }{\longrightarrow} A$ and the cdga quotient $A\sslash f$.
\end{rem}
In the affine classical case, for a classical LG model $(\Spec[R],W)$ with $W$ a non-zero divisor and $R$ a regular noetherian $k$-algebra of finite Krull dimension, there exists an equivalence between the triangulated categories (see \cite{buchweitz})
 \[ \underline{\mr{MCM}}(S) \simeq \Db[Z]/\Perf[Z]=:\Sing[Z], \]
where $S:=R/(W)$, $Z:=W^{-1}(0)$, and the category $\underline{\mr{MCM}}(S)$ denotes the stable triangulated category of finitely generated maximal Cohen--Macaulay modules over the quotient ring $S$.

In our shifted potential setting it is then tempting to expect a relationship between certain modules over a derived quotient $A\sslash f$ and a category analogous to the singularity category $\Sing[Z]$ (see \cite{orlov}). However, the following lemma shows that there is an obstruction to any such functor, as it cannot come from a simple restriction of scalars.
\begin{lem}\label{lem:nodbisa}
Let $(\Spec[A],f)$ be an affine LG model, and suppose $B=A\sslash f$ has bounded cohomology. For any $M\in \Der[B]$, if $M$ restricts to a perfect $A$-module then $M\simeq 0$.
\end{lem}
\begin{proof}
Consider $B$ as given by the model $A[u]$ described after Definition \ref{dfn:derivedquot}. Let us consider the short exact sequence of $A$-modules
\[ 0\to A\hookrightarrow B\overset{\partial_{u}}{\longrightarrow}  B[2]\to 0, \]
where the map $A\to B$ is simply the inclusion, and where $\partial_{u}$ is the $A$-linear map $u^{n}\mapsto nu^{n-1}$.
Assume $M$ restricts to a perfect $A$-module. Applying the functor $M\dTe_{A}\_$ we have the triangle
\[ M\to M\dTe_{A} B \to M\dTe_{A}B[2] \to M[1]. \]
The map $M\to M\dTe_{A} B$ has a retraction $M\dTe_{A}B\to M$ given by $m\otimes b\mapsto (-1)^{|m||b|} bm$, and so $M\dTe_{A} B \simeq M\oplus (M\dTe_{A} B)[2]$. Since $B$ has bounded cohomology and $M|_{A}$ lies in $\Perf[A]$ by hypothesis, $M\dTe_{A}B$ has bounded cohomology, as it is perfect over $B$.
If $M\dTe_{A}B\not\simeq 0$ then let $j$ be the least degree such that $H^{j}(M\dTe_{A}B)\not=0$.

We have
\[ 0\cong H^{j-2}(M\dTe_{A}B) \cong H^{j-2}(M)\oplus H^{j-2}(M\dTe_{A}B[2]) \cong H^{j-2}(M)\oplus H^{j}(M\dTe_{A}B). \]
But $H^{j}(M\dTe_{A}B)\not=0$, which is a contradiction. Therefore $M\dTe_{A}B$ must be equivalent to $0$ and, as $M$ is a retract of $M\dTe_{A}B$, we have that $M$ is equivalent to $0$.
\end{proof}
In the classical setup one would construct functors from the derived singularity category to the category $\underline{\mr{MCM}}(R/(W))$ by taking categorical operations closed in the ambient category of $R$-modules. To be more precise, we would like to be able to take mapping cones in the ambient derived category.

The lemma above shows that when $A\sslash f$ is cohomologically bounded, if there exists a relationship between $A\sslash f$-modules and the singularity category $\Sing[A,f]$ of Subsection \ref{subsec:shiftesing}, it must, at the very least, fall outside constructions inside of $\Perf[A]$.

At this time we are not able to identify a stable $(\infty,1)$-category of $A\sslash f$-modules which plays the role of $\underline{\mr{MCM}}(R/(W))$ in our current shifted potential setting.
\section{Shifted matrix factorizations}\label{sec:shiftedmatrix}
In this section we describe a naive dg-category $\MF{A}{f}$ of matrix factorizations associated to any given affine LG model $(\Spec[A],f)$. We show that this dg-category is not in general pretriangulated and thus we need to pass to its derived dg-category $\Ddg[\MF{A}{f}]$.
\begin{dfn}\label{dfn:naivedgmf}
Let $(\Spec[A],f)$ be an affine LG model. The \emph{naive dg-category of matrix factorizations} $\MF{A}{f}$ is the dg-category with objects given by tuples $F=(P,Q,\delta, \hbar)$, where $P,Q\in \Perfdg[A]$ and $\delta\in Z^{0}\Hom(P,Q)$, $\hbar\in Z^{-1}\Hom(Q,P)$ are morphisms such that
\[ \delta \hbar \simeq f_{0}^{Q}\cdot  \]
and
\[ \hbar \delta \simeq f_{0}^{P}\cdot,  \]
where the equivalences are at the homotopy category level and where $f_{0}^{P}\cdot ,f_{0}^{Q}\cdot $ denote the morphisms given by multiplication by $f_{0}$ in the $(\infty,1)$-category $\Perf[A]$.

An object in $\MF{A}{f}$ can be represented by a diagram
\[ \xymatrix{ P \ar[r]^{\delta} \ar@{.>}[d]_{ f_{0}^{P}\cdot } & Q \ar[dl]^{\hbar} \ar@{.>}[d]^{ f_{0}^{Q}\cdot } \\ P[-1] \ar[r]_{\delta[-1]} & Q[-1].  } \]
For any pair of objects $E=(P_{E},Q_{E},\delta_{E},\hbar_{E})$, $F=(P_{F},Q_{F},\delta_{F},\hbar_{F})\in \MF{A}{f}$, the complex of morphisms from $E$ to $F$ is given in degree $n$ by tuples $g=(r,t,\rho,\tau)$ with
\begin{itemize}
    \item $r\in\Hom_{\Perfdg[A]}^{n}(P_{E},P_{F})$,
    \item $t\in \Hom_{\Perfdg[A]}^{n}(Q_{E},Q_{F})$,
    \item $\rho\in \Hom_{\Perfdg[A]}^{n-1}(P_{E},Q_{F})$,
    \item $\tau\in \Hom_{\Perfdg[A]}^{n-2}(Q_{E},P_{F})$,
\end{itemize}
and the differential is specified in degree $n$ by
\[d_{\mr{MF}}g:=(\partial r, \partial t, \delta_{F}r-t\delta_{E}-\partial\rho, (-1)^{n}\hbar_{F}t-r\hbar_{E}-\partial \tau), \]
where $\partial$ denotes the differential of the morphism complexes of $\Perfdg[A]$.
The following diagram illustrates how the differential behaves as an obstruction to the homotopy condition in the two squares induced by $r$ and $t$:
\[ \xymatrix{  P_{E} \ar[r]^{\delta_{E}} \ar@{.>}[dr]^{\rho} \ar[d]_{r}  & Q_{E} \ar@{.>}[dr]^{\tau} \ar[d]^{t} \ar[r]^{\hbar_{E}}  &  P_{E}[-1] \ar[d]^{r[-1]} \\
 P_{F} \ar[r]_{\delta_{F}} & Q_{F} \ar[r]_{\hbar_{F}} & P_{F}[-1]. } \]
Composition is given, for any two composable morphisms $g=(r,t,\rho,\tau):E\to E'$ and $g'=(r',t',\rho',\tau'):E'\to E''$ of degrees $|g|=n$ and $|g'|=m$, by
\[ g'\circ g := (r'\circ r, t'\circ t, \rho'\circ r+(-1)^{m}t'\circ\rho, (-1)^{n} \tau' \circ t+ (-1)^{m}r'\circ \tau). \]
\end{dfn}
That the definition above does indeed produce a dg-category, i.e. that the differential squares to zero and that it is compatible with composition, can be checked by a routine calculation, which we leave to the interested reader.

In this dg-category, the zero object is given by $(0,0,0,0)$, and identity morphisms are given by the tuples $(\mr{id},\mr{id},0,0)$. Notice that we have a canonical non-zero object $(A,A,\mr{id}, f_{0}\cdot )$.

Let us write down a simple but very important non-trivial example of such a factorization.
\begin{ex}\label{ex:1}
Let $A= \mathbb{C}[\epsilon,\eta]$ with $|\epsilon|=|\eta|=-1$ and trivial differential, and let $f=[\epsilon]$.

Let $E=(P,Q,\delta, \hbar)$ be the matrix factorization given by $P=Ap\oplus Aq$ and $Q=Ar\oplus As$, with generators $p,q,r,s$ such that $|p|=0$, $|q|=-2$, $|r|=-2$, $|s|=-4$, and differentials $\partial p=0$, $\partial q=\epsilon p$, $\partial r=0$, $\partial s=\epsilon r$.

Now let $\delta(p)=0$, $\delta(q)=r$, $\hbar(r)=2\epsilon q$, $\hbar(s)=0$.

Notice that
\[ \hbar\delta (p) = 0, \qquad  \hbar \delta (q)=2\epsilon q, \qquad  \delta\hbar (r)=2\epsilon r, \qquad \delta \hbar (s) =0. \]
Let us then write $\beta,\gamma$ for the degree $-2$ maps defined by
\[ \beta(p)=-q, \qquad  \beta(q)=0, \qquad \gamma(r)=s, \qquad \gamma(s)=0. \]
Then
\begin{align*}
(\hbar \delta - \epsilon)(p)&=\partial \beta (p), & (\hbar \delta - \epsilon)(q)&=\partial \beta (q), \\
(\delta \hbar - \epsilon)(r)&=\partial \gamma(r), & (\delta \hbar-\epsilon)(s)&=\partial\gamma(s),
\end{align*}
and so we have $\delta\hbar \simeq  \epsilon\cdot $ and $\hbar \delta \simeq \epsilon\cdot $ in $\Perf[A]$.

Notice that $P\not\simeq Q$ and so $\delta$ cannot be an equivalence.
\end{ex}
Recall that in a dg-category, a cone object $K(g)$ associated to a closed degree-zero map $g:E\to F$ is by definition an object that quasi-represents the functor
\[ \mr{Cone}\big( \Hom(\_,E) \to \Hom(\_,F) \big) \]
induced by post-composition with $g$.

Similarly, for any $n\in \mathbb{Z}$ the shift $E[n]$ of an object $E$ is by definition an object quasi-representing the functor
\[ \Hom(\_,E)[n] \]
with values in the category of complexes.
\begin{rem}\label{rem:nocones}
    Let $A=\mathbb{C}[\epsilon]$ with $|\epsilon|=-1$ and $d(\epsilon)=0$. Put $f=[\epsilon]\in H^{-1}A$ and consider the objects
    \[ E=(A,A,\mr{id},\epsilon \cdot), \qquad F=(A[1],A[1],\mr{id},\epsilon\cdot) \]
    and the morphism $g:E\to F$ given by $g=(0,0,\sigma,0)$, where $\sigma:A\to A[1]$ is the usual shift map. We easily see that $d_{\mr{MF}} g = (0,0,0,0)$.

    However, one can check that if the cone were to be a factorization it would have the form
     \[ K(g) = (A[1]\oplus A[1], A[1]\oplus A[1], \delta, \hbar), \]
    where $\delta$ is given by the matrix
    \[\begin{pmatrix}
         1 & 1 \\ 0 & 1
     \end{pmatrix} \]
    and $\hbar$ by
    \[\begin{pmatrix}
         \epsilon\cdot  & 0 \\ 0 & \epsilon \cdot
    \end{pmatrix}.
    \]
    We can verify that $\hbar \delta- \epsilon\cdot  \mr{id}$ is just
    \[ \begin{pmatrix}
        0 &  \epsilon\cdot  \\ 0 & 0
    \end{pmatrix},
    \]
    which is not a boundary since $[\epsilon]\neq 0$ in $H^{-1}A$, and so $K(g)\not\in \MF{A}{f}$.
\end{rem}
The previous remark shows that the naive dg-category $\MF{A}{f}$ is not, in general, a pretriangulated dg-category. To remedy this situation we need to complete $\MF{A}{f}$ to a pretriangulated dg-category. Let us quickly recall the derived dg-category associated to a dg-category; see \cite{kellerdg} for a more detailed exposition.
\begin{dfn}\label{dfn:cofibrant}
Let $\C$ be a dg-category. A dg-module $\sP\in \Mod(\C)$ is said to be \emph{cofibrant} if for every surjective quasi-isomorphism $\M\to \N$ every closed degree-zero morphism $\sP\to \N$ factors through $\M$.
\end{dfn}
Here $\Mod(\C)$ denotes the dg-category of dg-modules over $\C$, given by dg-functors $\M:\C^{\mr{op}}\to C(k)$ with values in the dg-category $C(k)$ of complexes.
\begin{dfn}\label{dfn:derivedg}
    Let $\C$ be a dg-category. The \emph{derived dg-category} $\Ddg[\C]$ of $\C$ is the full dg-subcategory of cofibrant dg-modules in $\Mod(\C)$.
\end{dfn}
Derived dg-categories serve as completions for dg-categories. More precisely, we have the following (see \cite{kellerdg}).
\begin{lem}\label{lem:derivedg}
    Let $\C$ be a dg-category. The derived dg-category $\Ddg[\C]$ is pretriangulated, and we have an equivalence
    \[ H^{0}\Ddg[\C] \simeq Z^{0}\Mod(\C)[\mr{qiso}^{-1}], \]
    where $\mr{qiso}$ denotes the class of quasi-isomorphisms between dg-modules over $\C$.
\end{lem}
Recall that, as usual, cones and shifts can then be calculated directly in the triangulated category $Z^{0}\Mod(\C)[\mr{qiso}^{-1}]$. In other words, for a closed degree-zero map $g:\M\to \N$ of dg-modules over $\C$ we can calculate its cone as
\[ K(g)\cong \N\oplus \M[1], \qquad d(y,\sigma(x)):= (d_{\N}y+gx,-\sigma d_{\M}x). \]
\begin{rem}[{\cite{toendgnotes}}]\label{rem:functorialcones}
Recall that for a given idempotent complete triangulated category $\T$ which is not semisimple abelian, the mapping cone assignment in $\T$
\[ \mr{Mor}(\T) \to \T, \qquad (g:E\to F) \mapsto K(g) \]
is not functorial (see \cite{stevenson2018failure}).

On the other hand, if $\C$ is a pretriangulated dg-category then there exists an exact functor of stable $k$-linear $(\infty,1)$-categories
\[ \mr{Fun}(\Delta^{1},\C) \to \C, \qquad (g:\M\to \N) \mapsto \mr{Cofib}(g), \]
characterized by $h_{\mr{Cofib}(g)}\simeq 0\amalg_{h_{\M}}h_{\N}$, where $h_{(\_)}:\C\to \Mod(\C)$ is the dg-Yoneda embedding.
\end{rem}
As in the usual case, recall that one writes $\Perfdg[\C]$ for the dg-category of compact objects in $\Ddg[\C]$, which is an enhancement of the thick subcategory generated by the representable objects in $H^{0}\Ddg[\C]$.
\begin{dfn}\label{dfn:2period}
    Let $(\Spec[A],f)$ be an affine LG model and let $M\in \Db[A]$. The \emph{$f$-periodization} of $M$ is the 2-periodic complex $M_{f}$ described as
    \[ \xymatrix{ \underset{i\in 2\mathbb{Z}}{\bigoplus} M^{i} \ar@<3pt>[r]^{D} & \underset{i\in 2\mathbb{Z}+1}{\bigoplus} M^{i}, \ar@<3pt>^{D}[l] } \]
    where $D:= d_{M}- f_{0} \cdot $ for a representative $f_{0}$ of $f$.
\end{dfn}
Note that for this construction to be well defined, we first need to choose a bounded representative of $M$. This choice is possible since $A$ is concentrated in non-positive degrees.

There are two additional things to remark here. First, $D^{2}=0$, since
\begin{align*}
D(D(a))&=(d_{M}- f_{0}\cdot )(d_{M}a-f_{0}\cdot a) \\
&= d_{M}d_{M}a-d_{M}(f_{0}\cdot a)-f_{0}\cdot d_{M}a + f_{0}\cdot f_{0}\cdot a \\
&= 0 - \big(d_{M} (f_0\cdot a)+f_{0}\cdot d_{M}a\big) + f_{0}^{2}\cdot a = 0.
\end{align*}
Second, this construction is independent of the choice of representative of $f$: if $f_{1}=f_{0}+d_{A}b$ for some $b\in A^{-2}$, then the $f$-periodization $M_{f_{0}}$ defined via $d_{M}-f_{0}\cdot$ is quasi-isomorphic to the $f$-periodization $M_{f_{1}}$ defined via $d_{M}-f_{1}\cdot$. Indeed, multiplication by $\exp(b)=\sum_{n\geq 0}b^{n}/n!$, a finite sum on a bounded representative, satisfies $(d_{M}-f_{1}\cdot)\exp(b)=\exp(b)(d_{M}-f_{0}\cdot)$ and hence defines an isomorphism of complexes $M_{f_{0}}\to M_{f_{1}}$.
\begin{dfn}\label{dfn:cok}
    Let $(\Spec[A],f)$ be an affine LG model and let $E=(P,Q,\delta,\hbar)\in \MF{A}{f}$. We write $\cok_{f}(E)$ for the $f$-periodization $K(\delta)_{f}$ of the cone $K(\delta)$ of $\delta:P\to Q$.

    We say that $E$ is \emph{$f$-acyclic} if $\cok_{f}(E)$ is an acyclic complex.
\end{dfn}
The next lemma shows that this construction is well defined.
\begin{lem}\label{lem:cokdefined}
    Let $(\Spec[A],f)$ be an affine LG model. The $f$-periodization defines an exact functor
    \[ (\_)_{f}:\Db[A] \to \mr{D}_{\mathbb{Z}/2\mathbb{Z}}(\mathbb{C}) \]
    to the derived category of 2-periodic complexes over $\mathbb{C}$.
\end{lem}
\begin{proof}
    Let $M\in \Db[A]$ and identify it with a bounded representative. The data $(M,d_{M},-f_{0}\cdot)$ is a mixed complex in the sense of \cite[Definition 2.1]{kaledin}. Then $\mr{per}(M,d_{M},-f_{0}\cdot)$, as defined in \cite[Definition 2.3]{kaledin}, coincides with $M_{f}$. The construction in the terms described by Kaledin shows that $(\_)_{f}$ is an exact functor as claimed; see Lemma 2.6 and Corollary 2.7 in loc.\ cit.
\end{proof}
Let us quickly recall that for a discrete commutative algebra $R$ we say that an element $x\in R$ is regular if $x \cdot :R\to R$ is an injective map. This is the basic notion that defines regular sequences, and in particular it is an essential ingredient in the classical theory relating matrix factorizations and maximal Cohen--Macaulay modules over $R/(x)$.

In \cite{shaul} a notion of regularity for elements in degree 0 of commutative dg-algebras appears, as well as the corresponding notions of regular sequences and Cohen--Macaulayness. However, notice that in our situation the maps $f_{0} \cdot :A\to A[-1]$ are already nilpotent for any $f_{0}\in Z^{-1}A$, and so they can never be injective, even when considered as maps on total cohomology.

The following notion of regularity is inspired by a similar notion which appears in supergeometry (cf. \cite{schmidtt}), with the purpose of studying behaviors similar to those in the classical commutative algebra case.
\begin{dfn}\label{dfn:regular}
Let $(\Spec[A],f)$ be an affine LG model. We say that $f$ is \emph{$(-1)$-regular} if
\[ \mr{Ker}( f\cdot: H^{\ast}A \to H^{\ast}A) = fH^{\ast}A. \]
\end{dfn}
We present a number of small examples to illustrate our definition.
\begin{ex}\label{ex:2}
Let $A=\mathbb{C}[x,\epsilon]$ with $|\epsilon|=-1$, $|x|=0$ and $d_{A}=0$. We put $f=[x\epsilon]$, and see that this class is not $(-1)$-regular, since for any $\epsilon p(x)\in \epsilon\mathbb{C}[x]$ we have $[x\epsilon][\epsilon p(x)]=0$, but $[x\epsilon]H^{\ast}(A)\subsetneq \epsilon \mathbb{C}[x]$.
\end{ex}
\begin{ex}\label{ex:3}
Let $A$ and $f$ be as in Example \ref{ex:1}. The class $f$ is $(-1)$-regular, since $\mr{Ker}(f\cdot)$ is $\epsilon H^{\ast}(A)$.
\end{ex}
We can extend this definition to make sense for modules, since $f$ acts on the graded cohomology module of any object $M\in \Db[A]$.
\begin{dfn}\label{dfn:facyclic}
Let $(\Spec[A],f)$ be an affine LG model and let $M\in \Db[A]$. We say that $M$ is \emph{$f$-acyclic} if
\[\mr{Ker}(f\cdot :H^{\ast}M \to H^{\ast}M) = fH^{\ast}M. \]
\end{dfn}
The following lemma justifies the apparent clash of nomenclature with Definition \ref{dfn:cok}.
\begin{lem}\label{lem:regularityacyclic}
    Let $(\Spec[A],f)$ be an affine LG model, and let $M\in \Db[A]$ be an $f$-acyclic module. Then $M_{f}$ is acyclic.
\end{lem}
\begin{proof}
        By Lemma \ref{lem:cokdefined} we may identify $M$ with a bounded representative. Write $f_{0}$ for a representative of the class $f$. Let $0\not=\bar{m}=\sum_{j}m_{j}\in M_{f}$, with $m_{j}\in M^{j}$, be a homogeneous closed element, which without loss of generality we assume is of even degree. Let $n\in \mathbb{Z}$ be the largest integer with $m_{n}\not=0$. Since $D(\bar{m})=0$ we have
        \[ d_{M}m_{n}=f_{0}\cdot m_{n+2}=0 \]
        and
        \[ f_{0}\cdot m_{n}=d_{M}m_{n-2}. \]
        Thus $m_{n}$ is a cocycle and $f_{0}\cdot m_{n}$ is a coboundary, and so $f[m_{n}]=0$ in $H^{n-1}M$. Therefore, by the hypothesis on $M$, there exists an element $[z]\in H^{n+1}M$ with $f[z]=[m_{n}]$, and so $f_{0}\cdot z_{0}+d_{M}u_{n-1}=m_{n}$ for some $u_{n-1}\in M^{n-1}$ and some representative $z_{0}$ of $[z]$.

        Since
        \begin{align*} D(z_{0}-u_{n-1})&=(d_{M}-f_{0}\cdot)(z_{0}-u_{n-1})=d_{M}z_{0}-f_{0}\cdot z_{0} - d_{M}u_{n-1}+f_{0}\cdot u_{n-1}  \\&= 0-f_{0}\cdot z_{0}-d_{M}u_{n-1}+f_{0}\cdot u_{n-1}=-m_{n}+f_{0}\cdot u_{n-1},
        \end{align*}
        we have $[\bar{m}]=[\bar{m}+D(z_{0}-u_{n-1})]$, but in $\bar{m}+D(z_{0}-u_{n-1})$ the degree of the highest non-zero component is now at most $n-2$. Since $M$ is bounded, we can repeat this process finitely many times and see that $\bar{m}$ is a boundary. Hence every element of $H^{\ast}M_{f}$ vanishes.
\end{proof}
If $(\Spec[A],f)$ is an affine LG model, we will write $\Ac_{f}$ for the class of factorizations $E\in \MF{A}{f}$ which are $f$-acyclic. We write $h_{\Ac_{f}}$ for the image of $\Ac_{f}$ under the Yoneda embedding into $\Ddg[\MF{A}{f}]$.

Recall that for a class of objects $X\subseteq \C$ in a pretriangulated dg-category, the thick closure $\thk(X)$ is the smallest full stable subcategory containing $X$ and closed under retracts. In terms of homotopy categories, $H^{0}\thk(X)$ is the closure of $X$ under cones, shifts and direct summands in $H^{0}\C$. Similarly, we will write $\Loc(X)$ for the closure of $X$ under shifts, cones, and small coproducts.

We will now give a characterization of the subcategory $\Perfdg[\MF{A}{f}]$.
\begin{thm}\label{thm:perfacyclic}
Let $(\Spec[A],f)$ be an affine LG model and suppose $f$ is $(-1)$-regular. Then we have an equality of full subcategories of $\Ddg[\MF{A}{f}]$
\[ \thk(h_{\Ac_{f}}) = \Perfdg[\MF{A}{f}]. \]
\end{thm}
\begin{proof}
The representable objects of $\Ddg[\MF{A}{f}]$ generate $\Perfdg[\MF{A}{f}]$ as a thick subcategory, and so $\thk(h_{\Ac_{f}})\subseteq \Perfdg[\MF{A}{f}]$.

Now let $h_{E}$ be the object of $\Perfdg[\MF{A}{f}]$ represented by $E=(P,Q,\delta,\hbar)\in \MF{A}{f}$. By definition of a matrix factorization we have $P,Q\in \Perfdg[A]$, and therefore the cone $K(\delta)$ is also a perfect module over $A$. Since $f$ is $(-1)$-regular, the module $A$ is $f$-acyclic, and Lemma \ref{lem:regularityacyclic} implies that $A_{f}$ is acyclic. Hence, by exactness of $(\_)_{f}$, for every perfect module $M$ over $A$ the complex $M_{f}$ is acyclic, and so $K(\delta)_{f}\simeq 0$. Thus every representable object lies in $h_{\Ac_{f}}$, and we obtain the other inclusion.
\end{proof}
\subsection{Shifted singularity category}\label{subsec:shiftesing}
Let us start by recalling some basic definitions in derived algebraic geometry regarding the notion of smoothness; we refer to \cite{khan2018virtual} for details.
\begin{dfn}[{\cite[2.3.6]{khan2018virtual}}]\label{dfn:closedquasismooth}
 A closed immersion of derived schemes $i:Z\to X$ is \emph{quasi-smooth} if, Zariski locally on $X$, there is a morphism $g:X\to \mathbb{A}^{n}$ and a homotopy cartesian square in the category of derived schemes
 \[ \xymatrix{ Z \ar[r]^{i} \ar[d] & X \ar[d]^{g} \\ \{0\} \ar[r] & \mathbb{A}^{n}. } \]
 \end{dfn}
 \begin{dfn}[{\cite[2.3.13]{khan2018virtual}}]\label{dfn:quasismooth}
 A morphism $f:X\to Y$ of derived schemes is \emph{quasi-smooth} if, locally on $X$, it admits a factorization
 \[ X\to X' \to Y, \]
 where $X\to X'$ is a quasi-smooth closed immersion and $X'\to Y$ is smooth.
 \end{dfn}
 There is an alternative and useful characterization.
 \begin{thm}[{\cite[Proposition 2.3.14]{khan2018virtual}}]\label{thm:qsmooth}
  A morphism locally of finite presentation of derived schemes $X\to Y$ is quasi-smooth if and only if the relative cotangent complex $\mathbb{L}_{X/Y} \in \mr{Qcoh}(X)$ is perfect and of Tor-amplitude contained in $[-1,0]$.
 \end{thm}
 As usual, we will say that a derived scheme $X$ is quasi-smooth if its structure map to $\Spec[\mathbb{C}]$ is a quasi-smooth morphism of derived schemes.

 For classical schemes, there exists a familiar form of quasi-smoothness.
 \begin{thm}[{\cite[2.3.6 and 2.3.13]{khan2018virtual}}]\label{thm:qsmlci}
 A classical scheme $X$, locally of finite type over $\mathbb{C}$, is quasi-smooth if and only if it is a local complete intersection scheme.
 \end{thm}
In \cite{toenvezzosi} Toën and Vezzosi propose the following definition for a singularity category of shifted potentials when dealing with general pairs $(Y,f)$ where $Y$ is a derived Deligne--Mumford stack and $f$ is a shifted potential $Y\to \afp[-1]$. Let us slightly rephrase their definitions to our affine situation.

Let $\Spec[A]$ be an affine derived scheme and let $f:\Spec[A]\to \afp[-1]$ be a function of degree $-1$. This data is equivalent to a morphism of $A$-algebras
\[ A[\epsilon_{-1}]\to A, \]
where $A[\epsilon_{-1}]:=A\otimes_{\mathbb{C}}\mathbb{C}[\epsilon_{-1}]$, and its homotopy class determines an element in $H^{-1}A$ that we also denote by $f$; the cdga map sends $\epsilon_{-1}$ to a representative $f_{0}$ of $f$. In other words, this data is equivalent to an affine LG model $(\Spec[A],f)$.

We say that $M\in \Perfdg[A]$ is \emph{$f$-perfect} if the complex $\RHom_{A[\epsilon_{-1}]}(A,M)$ is cohomologically bounded; here $M$ is seen as an $A[\epsilon_{-1}]$-module with $\epsilon_{-1}$ acting via multiplication by $f_{0}$, while $A$ is seen as an $A[\epsilon_{-1}]$-module with $\epsilon_{-1}$ acting by zero.

Denote by $\Perfdg[A,f]\subseteq \Perfdg[A]$ the full $\infty$-subcategory of $f$-perfect complexes.

We write $\Sing[A,f]$ for the quotient
\[ (\Perfdg[A]/\Perfdg[A,f])^{\sharp}, \]
where $(\_)^{\sharp}$ denotes the idempotent completion functor.

As pointed out in \cite{toenvezzosi}, this quotient can be upgraded to a quasi-coherent stack of dg-categories over $\Spec[A]$. The main geometric property of this stack is reflected in the following proposition, which deals with derived Deligne--Mumford stacks. We reproduce the statement as presented in \cite{toenvezzosi}.
\begin{prop}[{\cite[Proposition 2.3.1]{toenvezzosi}}]\label{prop:supportsing}
     Let $Y$ be a quasi-smooth derived Deligne--Mumford stack and $f:Y\to \afp[-1]$ a function of degree $-1$.

     As a quasi-coherent stack of dg-categories on $Y$, $\Sing[Y,f]$ is supported on the closed locus where $f:Y\to \afp[-1]$ is not quasi-smooth.
 \end{prop}
 \subsection{Orlov's equivalence for \texorpdfstring{$(-1)$}{(-1)}-shifted potentials}\label{sec:main}
 We will now further characterize $f$-perfect modules via our 2-periodization $(\_)_{f}$.
 \begin{thm}\label{thm:fperfisfacyclic}
 Let $(\Spec[A],f)$ be an affine LG model, and let $M\in \Perfdg[A]$. Then $M$ is $f$-perfect if and only if $M_{f}\simeq 0$.
 \end{thm}
 \begin{proof}
 Write $f_{0}$ for a representative of $f$, and identify $M$ with a bounded representative. Recall that in $\RHom_{A[\epsilon_{-1}]}(A,M)$ the modules $A$ and $M$ are seen as $A[\epsilon_{-1}]$-modules via $\epsilon_{-1}\mapsto 0$ and $\epsilon_{-1}\mapsto f_{0}$, respectively. Consider the semi-free resolution of $A$ as an $A[\epsilon_{-1}]$-module given by the quasi-isomorphism
 \[ P:=A[\epsilon_{-1},u] \to A, \]
 where $|u|=-2$, $du=\epsilon_{-1}$, and $u,\epsilon_{-1} \mapsto 0$.

 Any map $\phi^{i}\in \RHom_{A[\epsilon_{-1}]}(A,M)\simeq \Hom_{A[\epsilon_{-1}]}(P,M)$ of degree $i$ is then determined by its values on the powers $u^{n}$, and let us write $\phi^{i}_{n}:=\phi^{i}(u^{n}/n!)$, an element of degree $i-2n$. By definition $\partial(\phi^{i})=d_{M}\phi^{i}-(-1)^{i}\phi^{i}d_{P}$, and so
 \[ (\partial\phi^{i})_{n}=d_{M}\phi^{i}_{n}-f_{0}\cdot\phi^{i}_{n-1}. \]
 Since we have $\Hom_{A[\epsilon_{-1}]}(P,M)^{i}\cong \prod_{n\geq 0}M^{i-2n}$ and $M$ is bounded, the previous equality gives an isomorphism of complexes
 \[ \RHom_{A[\epsilon_{-1}]}(A,M) \cong (M[t], d_{M}-tf_{0}\cdot) \]
 with $|t|=2$, given by $\phi^{i}\mapsto \sum_{n} \phi^{i}_{n}t^{n}$.

 Notice that $M[t,t^{-1}]$, with differential $d_{M}-tf_{0}\cdot$, is precisely the 2-periodization $M_{f}$ of $M$, and that
 \[ M[t,t^{-1}] \simeq \mr{colim}(M[t]\overset{t\cdot}{\longrightarrow} M[t][2]\overset{t\cdot}{\longrightarrow} M[t][4] \overset{t\cdot}{\longrightarrow} \dots ), \]
 and so
 \[ H^{i}M[t,t^{-1}] \cong \underset{r\geq 0}{\mr{colim}}\,H^{i+2r} M[t]. \]
 Now suppose that $M$ is $f$-perfect, so that $\RHom_{A[\epsilon_{-1}]}(A,M)\simeq M[t]$ is cohomologically bounded. In turn this means that $H^{i}M[t]\simeq 0$ for $|i| \gg 0$, and so
 \[ H^{i}M[t,t^{-1}] \simeq H^{i \bmod 2}M_{f} \simeq 0. \]
 For the converse, consider the exact sequence
 \[ 0\to M[t][-2] \overset{t\cdot}{\longrightarrow} M[t] \to M \to 0 \]
 and its long exact sequence in cohomology
 \[ \dots \to H^{i-1}M \to H^{i}(M[t][-2])\cong H^{i-2}M[t] \overset{t\cdot}{\longrightarrow} H^{i}M[t] \to H^{i}M \to \dots \]
 As $M\in \Perf[A]$ has bounded cohomology, for high enough $i$ the map $t\cdot : H^{i-2}M[t]\to H^{i}M[t]$ is an isomorphism, so if $M_{f}\simeq 0$ the colimit vanishes and we must have $H^{i}M[t]\simeq 0$ for large enough $i$. Since $M$ is bounded and $|t|=2$, we also have $H^{i}M[t]=0$ for $i\ll 0$, and so $M[t]$ is cohomologically bounded.
 \end{proof}
 As a corollary we get the following.
 \begin{cor}\label{cor:regularvanishes}
 Let $(\Spec[A],f)$ be an affine LG model and let $E=(P,Q,\delta,\hbar)\in \MF{A}{f}$ be a matrix factorization. Then $E$ is $f$-acyclic if and only if $K(\delta)\simeq 0$ in $\Sing[A,f]$.
 \end{cor}
 \begin{proof}
 By Theorem \ref{thm:fperfisfacyclic}, the subcategory $\Perf[A,f]$ is the kernel of the restriction of the exact functor $(\_)_{f}$ to $\Perf[A]$. In particular it is closed under retracts, and so an object of $\Perf[A]$ becomes trivial in $\Sing[A,f]$ if and only if it is $f$-perfect. The claim now follows from Definition \ref{dfn:cok} and Theorem \ref{thm:fperfisfacyclic}.
 \end{proof}
In fact, we can now describe the functor relating matrix factorizations and $\Sing[A,f]$ for any affine LG model $(\Spec[A],f)$.
\begin{prop}\label{prop:comparison}
    Let $(\Spec[A],f)$ be an affine LG model. There is a functor of stable $(\infty,1)$-categories
    \[ \xymatrix{ \frac{\Perfdg[\MF{A}{f}]}{\thk(h_{\Ac_{f}})} \ar[rr]^{\bar{K}(\_)} & &  \Sing[A,f]. }  \]
\end{prop}
\begin{proof}
    Consider the functor $K(\_):\MF{A}{f}\to \Perf[A]$ defined by taking $E=(P,Q,\delta,\hbar)$ to the cone $K(\delta)$. Now let us extend this functor along the Yoneda embedding $h_{(\_)}:\MF{A}{f}\to \Ddg[\MF{A}{f}]$ and obtain a colimit-preserving functor
    \[ \tilde{K}(\_):\Ddg[\MF{A}{f}]\to \Ddg[A]. \]
    This functor preserves compact objects, and for $E=(P,Q,\delta,\hbar)$ we have $\tilde{K}(h_{E})\simeq K(\delta)$.

    By Theorem \ref{thm:fperfisfacyclic} and Corollary \ref{cor:regularvanishes}, if $E\in \Ac_{f}$ then $\tilde{K}(h_{E})$ is $f$-perfect. By exactness of $\tilde{K}$ this functor then sends $\thk(h_{\Ac_{f}})$ into $\Perf[A,f]$, and so it induces the composition $\bar{K}$:
    \[ \xymatrix{ \frac{\Perfdg[\MF{A}{f}]}{\thk(h_{\Ac_{f}})} \ar[rr]^{\tilde{K}(\_)} & &  \frac{\Perf[A]}{\Perf[A,f]} \ar[r]^{(\_)^{\sharp}} & \Sing[A,f]. } \qedhere \]
\end{proof}
\begin{ex}\label{ex:5}
Let $(\Spec[A],f)$ be an affine LG model. Take $F=(Ap\oplus Aq,Ar\oplus As,\delta,\hbar)\in \MF{A}{f}$ with $|p|=0$, $|q|=-2$, $|r|=-2$, $|s|=-4$ and differentials as in Example \ref{ex:1} with $\epsilon$ replaced by $f_{0}$, that is, $\partial p=0$, $\partial q=f_{0}p$, $\partial r=0$, $\partial s=f_{0}r$.

Let $\delta, \hbar$ be defined by $\delta(p)=0$, $\delta(q)=r$, $\hbar(r)=2f_{0}q$, $\hbar(s)=0$. The calculations of Example \ref{ex:1} show that this is in fact a factorization.

We see that $\tilde{K}(h_{F})\simeq (Ap\oplus Aq)[1]\oplus Ar\oplus As$, where the differential $\partial_{F}$ acts by
\[ \xymatrix@C=15pt@R=10pt{ \sigma p\ar@{|->}[r] & 0, & \sigma q\ar@{|->}[r] & r+f_{0}\cdot\sigma p,  \\ r \ar@{|->}[r] & 0, & s \ar@{|->}[r] & f_{0}\cdot r. }\]
Performing the change of basis $r'=r+f_{0}\cdot\sigma p$, $s'=s+f_{0}\cdot\sigma q$ we have $\partial_{F} r'=0$ and $\partial_{F} s'=0$, and so $\tilde{K}(h_{F})\simeq A\sigma q\oplus Ar'\oplus A\sigma p\oplus As'$ with differential zero except on $\sigma q$, which is sent to $r'$.

But then the summand $A\sigma q\oplus Ar'$ is contractible, since it admits a contracting homotopy sending $r'=r+f_{0}\cdot\sigma p$ to $\sigma q$ and $\sigma q$ to $0$.

This shows that
\[ \tilde{K}(h_{F})\simeq A[1]\oplus A[4]. \]
\end{ex}
Before moving on to the main result of this work, we should present a number of technical notions that we will use to perform our calculations.

We will reproduce a result as it appears originally in \cite{kellercy}, and we similarly fix the necessary notation and definitions as they appear in Keller's original paper.

First, let $\Q=(\Q_0,\Q_1)$ be a finite graded quiver over $k$ and let us write $R$ for the discrete $k$-category on the vertices $\Q_{0}$, by which we mean the category with objects $\Q_{0}$ and graded morphisms $\Hom_{R}(x,y)=\delta_{x,y}k$.

The path category $T=T_{R}(\Q)$ is the tensor category with objects $\Q_{0}$ and for which $T(x,y)$ is the graded $k$-vector space spanned by the paths from $x$ to $y$ of length $n\geq 0$. In other words, it is the graded module
\[ R\oplus \Q\oplus (\Q\otimes_{R}\Q) \oplus (\Q\otimes_{R}\Q\otimes_{R}\Q)\oplus \dots \]
Now suppose that $T_{R}(\Q)$ is equipped with a dg-category structure given by a differential $d_{T}$, and that $\Q$ admits a filtration
\[ F_{0}\subset F_{1}\subset\dots \subset F_{N}=\Q, \]
where each $F_{i}$ has $\Q_{0}$ as objects, $\Hom_{F_{0}}(x,y)=0$ and $d_{T}(F_{i})\subseteq T_{R}(F_{i-1})$.

Keller considers the $T$-bilinear extension $\rho$ of the map
\[ v_{1}\dots v_{n}\mapsto  \sum_{i=1}^{n}v_{1}\dots v_{i-1}\otimes v_{i}\otimes v_{i+1} \dots v_{n},  \]
 where $v_{i}:x_{i}\to x_{i-1}$ are arrows in $\Q_{1}$.

Here trivial paths are sent to $0$, and empty products are interpreted as identity paths.

This is a map
\[ \rho: T\otimes_{R}T\otimes_{R}T \to T \otimes_{R} \Q\otimes_{R} T. \]
Write $\partial_{\Q}$ for the composition
\[ T\otimes_{R}\Q\otimes_{R}T \overset{d_{T\otimes T\otimes T}}{\longrightarrow} T\otimes_{R}T\otimes_{R}T \overset{\rho}{\longrightarrow} T\otimes_{R}\Q\otimes_{R}T. \]
\begin{prop}[{\cite[Proposition 3.7]{kellercy}}]\label{prop:resolution}
    \leavevmode
    \begin{enumerate}
        \item We have $\partial_{\Q}^{2}=0$, and $(T\otimes_{R}\Q\otimes_{R}T,\partial_{\Q})$ is a cofibrant dg-bimodule.
        \item There is an exact sequence
        \[ 0\to T\otimes_{R}\Q\otimes_{R}T \overset{\bar{\alpha}}{\longrightarrow} T\otimes_{R}T \overset{\mu}{\longrightarrow} T \to 0, \]
        where $\mu$ is given by composition and the first map $\bar{\alpha}$ is determined by
        \[ u\otimes v\otimes w \mapsto uv\otimes w - u\otimes vw. \]
        The cone of $\bar{\alpha}$ is a strictly perfect cofibrant resolution of the bimodule $T$ over $T\otimes T^{\mr{op}}$.
    \end{enumerate}
\end{prop}
This result should be understood as a way to compute resolutions of any such tensor dg-category $T$ over its diagonal.

Note, however, that for our purposes, instead of computing the cone of the map $\bar{\alpha}$ as a cofibrant replacement, we can regard $T$ as the cofiber of $\bar{\alpha}$ in the $(\infty,1)$-category of $T$-bimodules, by means of the cofiber sequence
\[ (T\otimes_{R} \Q\otimes_{R} T,\partial_{\Q}) \overset{\bar{\alpha}}{\longrightarrow} T\otimes_{R} T\overset{\mu}{\longrightarrow} T. \]
Furthermore, for any left dg-module $M$ over $T$ we can extend this result by applying $\_\dTe_{T}M$ to the exact sequence of Proposition \ref{prop:resolution}. In other words, we obtain an equivalence
\[ \mr{Cofib}(\bar{\alpha}_{M}) \simeq M, \]
where $\bar{\alpha}_{M}: T\otimes_{R}\Q\otimes_{R}M\to T\otimes_{R}M$ is the map induced by
\[ u\otimes v\otimes m \mapsto uv\otimes m - u\otimes vm. \]
\begin{ex}\label{ex:Iquiver}
Let  $\Q$ be the graded quiver with two objects $v_{1}, v_{2}$ and with Hom complexes given by
\[ \Hom^{0}(v_{1},v_{2})=e_{1}k, \qquad \Hom^{-1}(v_{2},v_{1})=e_{2}k, \]
with trivial differential. This quiver satisfies the hypotheses of Keller's construction above, and so its path dg-category can be described as the dg-category with objects $v_{1},v_{2}$ and Hom complexes generated by the paths. If $T=T_{R}(\Q)$, then for example the paths $v_{1}\to v_{1}$ span the complex
\[ T(v_{1},v_{1}) = 1_{v_{1}}k\oplus (e_{2}e_{1})k \oplus (e_{2}e_{1}e_{2}e_{1})k \oplus \dots \oplus (e_{2}e_{1})^{n}k \oplus\dots = \bigoplus_{n\geq 0}(e_{2}e_{1})^{n}k, \]
where $(e_{2}e_{1})^{0}, (e_{1}e_{2})^{0}$ are by definition the trivial paths $1_{v_{1}}$, $1_{v_{2}}$.
In general we have
\[ T(v_{1},v_{2}) = \bigoplus_{n\geq 0} (e_{1}e_{2})^{n}e_{1}k, \qquad T(v_{2},v_{2})= \bigoplus_{n\geq 0}(e_{1}e_{2})^{n}k, \qquad T(v_{2},v_{1}) =\bigoplus_{n\geq 0}(e_{2}e_{1})^{n}e_{2}k. \]
We can then give a strict model for $T\otimes_{R}\Q \otimes_{R} T$, with complexes calculated as in Keller's construction. For example,
\begin{align*}
(T\otimes_{R} \Q\otimes_{R} T)(v_{1},v_{2})
&\cong \bigoplus_{v}(T\otimes_{R} \Q)(v,v_{2})\otimes T(v_{1},v) \\
&\cong \bigoplus_{v}\Big(\bigoplus_{w} T(w,v_{2})\otimes \Q(v,w)\Big)\otimes T(v_{1},v) \\
&\cong \big(T(v_{2},v_{2})\otimes \Q(v_{1},v_{2})\otimes T(v_{1},v_{1})\big) \oplus \big(T(v_{1},v_{2})\otimes \Q(v_{2},v_{1})\otimes T(v_{1},v_{2})\big) \\
&\cong \big(\oplus_{n}(e_{1}e_{2})^{n}k\otimes e_{1}k \otimes \oplus_{m}(e_{2}e_{1})^{m}k\big) \\
&\qquad \bigoplus \big(\oplus_{i}(e_{1}e_{2})^{i}e_{1}k\otimes e_{2}k\otimes \oplus_{j}(e_{1}e_{2})^{j}e_{1}k\big) \\
&\cong \bigoplus_{n,m} k[n+m]\oplus\bigoplus_{i,j} k[i+j+1],
\end{align*}
and the map $\bar{\alpha}$ is given by
\[ \xymatrix@R=1pt@!C{ (e_{1}e_{2})^{n}\otimes e_{1}\otimes (e_{2}e_{1})^{m} \ar@{|->}[r] & (e_{1}e_{2})^{n} e_{1}\otimes (e_{2}e_{1})^{m} - (e_{1}e_{2})^{n}\otimes (e_{1}e_{2})^{m}e_{1},   \\
(e_{1}e_{2})^{i}e_{1}\otimes e_{2}\otimes (e_{1}e_{2})^{j}e_{1} \ar@{|->}[r] &  (e_{1}e_{2})^{i+1}\otimes (e_{1}e_{2})^{j}e_{1}-(e_{1}e_{2})^{i}e_{1}\otimes (e_{2}e_{1})^{j+1}. } \]
In general we have
\begin{align*}
(T\otimes \Q\otimes T)(v_{1},v_{1})
&\cong \big(\oplus_{n}(e_{2}e_{1})^{n}e_{2}k\otimes e_{1}k\otimes \oplus_{m}(e_{2}e_{1})^{m}k\big) \\
&\qquad \bigoplus \big(\oplus_{i}(e_{2}e_{1})^{i}k\otimes e_{2}k\otimes \oplus_{j}(e_{1}e_{2})^{j}e_{1}k\big) \\
&\cong \bigoplus_{n,m}k[n+m+1]\oplus\bigoplus_{i,j} k[i+j+1], \\[4pt]
(T\otimes \Q\otimes T)(v_{2},v_{1})
&\cong \big(\oplus_{n}(e_{2}e_{1})^{n}e_{2}k\otimes e_{1}k\otimes \oplus_{m}(e_{2}e_{1})^{m}e_{2}k \big) \\
&\qquad \bigoplus \big(\oplus_{i}(e_{2}e_{1})^{i}k\otimes e_{2}k\otimes \oplus_{j}(e_{1}e_{2})^{j}k \big) \\
&\cong\bigoplus_{n,m} k[n+m+2]\oplus  \bigoplus_{i,j}k[i+j+1], \\[4pt]
(T\otimes \Q\otimes T)(v_{2},v_{2})
&\cong \big(\oplus_{n}(e_{1}e_{2})^{n} k\otimes e_{1} k\otimes \oplus_{m}(e_{2}e_{1})^{m}e_{2} k\big) \\
&\qquad \bigoplus \big(\oplus_{i}(e_{1}e_{2})^{i}e_{1}k\otimes e_{2}k\otimes \oplus_{j}(e_{1}e_{2} )^{j}k \big) \\
&\cong\bigoplus_{n,m} k[n+m+1]\oplus \bigoplus_{i,j}k[i+j+1].
\end{align*}
We also have
\begin{align*}
(T\otimes T)(v_{1},v_{1})
&\cong \big(\oplus_{n}(e_{2}e_{1})^{n}k\otimes \oplus_{m}(e_{2}e_{1})^{m}k\big)\bigoplus \big(\oplus_{i}(e_{2}e_{1})^{i}e_{2}k\otimes\oplus_{j}(e_{1}e_{2})^{j}e_{1}k  \big) \\
&\cong  \bigoplus_{n,m}k[n+m]\oplus \bigoplus_{i,j} k[i+j+1], \\[4pt]
(T\otimes T)(v_{1},v_{2})
&\cong \big(\oplus_{n}(e_{1}e_{2})^{n}e_{1}k\otimes \oplus_{m}(e_{2}e_{1})^{m}k \big)\bigoplus \big( \oplus_{i}(e_{1}e_{2})^{i}k\otimes \oplus_{j}(e_{1}e_{2})^{j}e_{1}k\big) \\
&\cong \bigoplus_{n,m}k[n+m] \oplus \bigoplus_{i,j}k[i+j], \\[4pt]
(T\otimes T)(v_{2},v_{2})
&\cong \big(\oplus_{n}(e_{1}e_{2})^{n}e_{1}k\otimes \oplus_{m}(e_{2}e_{1})^{m}e_{2}k \big)\bigoplus \big( \oplus_{i}(e_{1}e_{2})^{i}k\otimes \oplus_{j}(e_{1}e_{2})^{j}k\big) \\
&\cong \bigoplus_{n,m}k[n+m+1] \oplus \bigoplus_{i,j}k[i+j], \\[4pt]
(T\otimes T)(v_{2},v_{1})
&\cong \big(\oplus_{n}(e_{2}e_{1} )^{n}k\otimes \oplus_{m}(e_{2}e_{1})^{m}e_{2}k \big)\bigoplus \big( \oplus_{i}(e_{2}e_{1})^{i}e_{2}k\otimes \oplus_{j}(e_{1}e_{2})^{j}k\big) \\
&\cong \bigoplus_{n,m}k[n+m+1] \oplus \bigoplus_{i,j}k[i+j+1].
\end{align*}
Then the resolution of $T$ is given simply by calculating the cone of $\bar{\alpha}$ on these Hom complexes. Namely,
\[ \mr{Cone}(\bar{\alpha})(v_{i},v_{j}) \simeq \big((T\otimes \Q\otimes T)(v_{i},v_{j})[1] \oplus (T\otimes T)(v_{i},v_{j}) \big), \]
where the differential is
\[ \begin{pmatrix}
 0 & 0 \\ \bar{\alpha}_{i,j}& 0
 \end{pmatrix}, \]
since the differential of our quiver $\Q$ vanishes; here $\bar{\alpha}_{i,j}$ is the evaluation of $\bar{\alpha}$ at $(v_{i},v_{j})$.
\end{ex}
We now present the main result of this article.
\begin{thm}\label{thm:orlov}
Let $(\Spec[A],f)$ be an affine LG model. The functor $\tilde{K}$ of Proposition \ref{prop:comparison} induces an equivalence
\[ \xymatrix{ \frac{\Ddg[\MF{A}{f}]}{\Loc(h_{\Ac_{f}})} \ar[r]^{\simeq} & \frac{\Ddg[A]}{\Loc(\Perf[A,f])}. } \]
\end{thm}
\begin{proof}
Let $\Q$ be the graded quiver of Example \ref{ex:Iquiver} and $T=T_{R}(\Q)$. Consider the stable $(\infty,1)$-category
\[\D = \Mod(T,\Ddg[A]) \]
obtained by localizing at vertex-wise equivalences.

Objects in this dg-category can be represented by diagrams
\[ \xymatrix{ P \ar^{\delta}[r] & Q  \ar[r]^{\hbar} & P[-1]  }\]
with $P,Q$ in $\Ddg[A]$ and maps of dg-modules $\delta,\hbar$, without any further condition. Applying the resolution in Example \ref{ex:Iquiver} we calculate the derived mapping complexes between two such objects $E=(P_{E},Q_{E},\delta_{E},\hbar_{E})$, $F=(P_{F},Q_{F},\delta_{F},\hbar_{F})$: their homogeneous elements are quadruples of maps $(r,t,\rho,\tau)$
\[ \xymatrix{P_{E} \ar[d]^{r} \ar[r]^{\delta_{E}} \ar[dr]^{\rho} & Q_{E} \ar[dr]^{\tau} \ar[d]^{t} \ar[r]^{\hbar_{E}} & P_{E}[-1] \ar[d]^{r[-1]} \\ P_{F} \ar[r]^{\delta_{F}} & Q_{F} \ar[r]^{\hbar_{F}} & P_{F}[-1],} \]
with differential and composition given just as in Definition \ref{dfn:naivedgmf}.

A rudimentary calculation shows that there exists a quasi-fully faithful embedding of dg-categories $\MF{A}{f}\hookrightarrow \D$.

Furthermore, $\MF{A}{f}$ is a subcategory of compact objects in $\D$. Indeed, let $E\in \MF{A}{f}$ and $X_{i}=(P_{i},Q_{i},\delta_{i},\hbar_{i})\in \D$, and recall that coproducts in $\D$ are calculated object-wise, so
\[ \bigoplus X_{i} =\Big(\bigoplus P_{i},\bigoplus Q_{i},\bigoplus \delta_{i},\bigoplus \hbar_{i}\Big). \]
Then the Hom complex
\[ \Hom_{\D}\Big(E,\bigoplus X_{i}\Big) \]
is calculated by object-wise maps as we just described, and since the components of $E$ are perfect $A$-modules this means that we have
\[ \Hom_{\D}\Big(E,\bigoplus X_{i}\Big) \simeq \bigoplus \Hom_{\D}(E,X_{i}). \]
We then have that $\Ddg[\MF{A}{f}] \simeq \Loc_{\D}(\MF{A}{f})$ and $\Perfdg[\MF{A}{f}]\simeq \thk_{\D}(\MF{A}{f})$.

Now let us consider the functor
\[ \iota:\Ddg[A] \to \D, \qquad M\mapsto (0,M,0,0). \]
We will now show that there is an equivalence of mapping complexes in $\Der[k]$, natural in $E\in \D$ and $F\in \Ddg[A]$,
\begin{equation}\label{eq:adjoint}\Hom_{A}(\bar{K}_{\D}(E),F) \simeq \Hom_{\D}(E,\iota(F)), \end{equation}
where $\bar{K}_{\D}:\D\to\Ddg[A]$ is the functor sending
$E=(P_E,Q_E,\delta_E,\hbar_E)$ to the cofiber of $\delta_E:P_E\to Q_E$ in $\Ddg[A]$. Under the fully faithful embedding $\Ddg[\MF{A}{f}]\hookrightarrow\D$, the restriction of this functor coincides with the one in Proposition \ref{prop:comparison}. In other words,
\[
\bar{K}_{\D}|_{\Ddg[\MF{A}{f}]}\simeq\tilde{K}.
\]
For any $E\in \D$ we then compute
\[ \Hom_{\D}(E,(0,F,0,0))  \]
using Example \ref{ex:Iquiver}, and we obtain
\begin{equation}\label{eq:cofib}
\begin{split}
\Hom_{\D}(E,\iota(F))\simeq \mr{Cofib}\big(&\Hom_{T\otimes_{k}A}(T\dTe_{R} E,\iota(F)) \\
&\overset{\bar{\alpha}_{E}^{\ast}}{\longrightarrow} \Hom_{T\otimes_{k}A}(T\dTe_{R} \Q\dTe_{R} E,\iota(F))\big)[-1].
\end{split}
\end{equation}
Here $\bar{\alpha}_{E}^{\ast}$ is the pullback along $\bar{\alpha}_{E}$.

We can calculate this by using the adjunction
\[ \Hom_{T\otimes_{k}A}(T\dTe_{R} X, Y) \simeq \Hom_{R\otimes_{k}A}(X, Y_{R}), \]
where $Y_{R}$ denotes the restriction of $Y$ to $R\otimes_{k}A$.
Therefore, after shifting by $[1]$, the equivalence \eqref{eq:cofib} becomes
\[ \Hom_{\D}(E,\iota(F))[1]\simeq \mr{Cofib}\big(\Hom_{R\otimes_{k}A}(E_{R},(0,F)) \overset{\bar{\alpha}_{E}^{\ast}}{\longrightarrow} \Hom_{R\otimes_{k}A}(\Q\dTe_{R} E,(0,F)) \big), \]
calculated in $R\otimes_{k} A$-modules. But this is
\[ \mr{Cofib}\Big(\bigoplus_{i\in\{1,2\}} \Hom_{A}(E(v_{i}),(0,F)(v_{i})) \overset{\bar{\alpha}^{\ast}_{E}}{\longrightarrow} \bigoplus_{i\in \{1,2\}}\Hom_{A}((\Q\dTe_{R}E)(v_{i}),(0,F)(v_{i})) \Big). \]
One can check that $(\Q\dTe_{R} E)(v_{1}) \simeq E(v_{2})[1]$ and similarly $(\Q\dTe_{R} E)(v_{2}) \simeq E(v_{1})$, and so we have
\begin{align*} &\mr{Cofib}\big( 0\oplus \Hom(E(v_{2}),F) \to \Hom(E(v_{2})[1],0)\oplus \Hom(E(v_{1}),F) \big) \\ &\qquad \simeq \mr{Cofib} \big( \Hom(E(v_{2}),F)\to \Hom(E(v_{1}),F) \big).
\end{align*}
Finally we get
\begin{align*} \Hom_{\D}(E,\iota(F)) &\simeq \mr{Cofib}\big( \Hom(E(v_{2}), F)\overset{-E(e_{1})^{\ast}}{\longrightarrow}\Hom(E(v_{1}), F) \big)[-1] \\ &\simeq \Hom_{A}(\bar{K}_{\D}(E), F ).  \end{align*}
In other words, we have an adjunction
\[ \bar{K}_{\D}: \D \rightleftarrows \Ddg[A] : \iota, \]
with $\bar{K}_{\D}$ left adjoint to $\iota$.

Write $\mathbb{U}$ for the object of $\Ddg[\MF{A}{f}]$ represented by $(A,A,\mr{id},f_{0}\cdot)$, and see that $\tilde{K}(\mathbb{U})\simeq 0$. For convenience write $\M$ for $\Ddg[\MF{A}{f}]$ seen as a subcategory of $\D$ by the argument above. We want to calculate the kernel of $\tilde{K}$.

By \cite[Proposition 5.6]{gepner} we have a sequence of stable $(\infty,1)$-categories
\[ \Loc_{\M}(\mathbb{U}) \overset{i}{\longrightarrow} \M \overset{\pi}{\longrightarrow} \M/\Loc_{\M}(\mathbb{U}), \]
and $\pi$ is a Bousfield localization admitting a right adjoint $\pi_{\ast}$. Moreover, by \cite[Lemma A.2.8]{harpaz} the inclusion $i$ has a right adjoint $i^{!}$.

Furthermore, there is a cofiber sequence for any object $E\in \M$
\begin{equation}\label{eq:ses} ii^{!}E \to E \to \pi_{\ast}\pi E \end{equation}
by \cite[Remark A.2.9]{harpaz}. Note that since $\Loc_{\M}(\mathbb{U})\subseteq \mr{Ker}(\tilde{K})$ we have $\tilde{K}(E)\simeq \tilde{K}(\pi_{\ast}\pi E)$.

By \cite[Corollary A.2.4]{harpaz}, $\pi_{\ast}$ induces an equivalence $\M/\Loc_{\M}(\mathbb{U})\simeq \mathbb{U}^{\perp}\cap \M$.

We will show that $\Loc_{\M}(\mathbb{U})$ is the whole of $\mr{Ker}(\tilde{K})$. Write $z$ for the central element $(e_{1}e_{2})^{2}+(e_{2}e_{1})^{2}$ of degree $-2$ in the path algebra associated to $\Q$, and notice that for any $E=(P,Q,\delta,\hbar)\in \M$ there is an action of $z$ on $E$ given by
\[z_{P}:P\overset{(\hbar\delta)^{2}}{\longrightarrow} P[-2] \]
 and
 \[ z_{Q}:Q\overset{(\delta\hbar)^{2}}{\longrightarrow} Q[-2]. \]
We then get graded $k[z]$-module structures on $H^{\ast}P$ and $H^{\ast}Q$. Suppose that $E$ is in $\MF{A}{f}$. Then, since $f^{2}=0$, $\delta\hbar\simeq f_{0}\cdot$ and $\hbar\delta \simeq f_{0}\cdot$, the element $z$ acts trivially on both $H^{\ast}P$ and $H^{\ast}Q$.

On the other hand, by \cite[Lemmas 2.3(2), 2.4(2) and 4.3]{benson} applied to the ideal $(z)\subseteq k[z]$, the objects $(P,Q,\delta,\hbar)$ of $\D$ for which every element of $H^{\ast}P$ and of $H^{\ast}Q$ is annihilated by a power of $z$ form a localizing subcategory. As this subcategory contains $\MF{A}{f}$, we obtain that for a general $E=(P,Q,\delta,\hbar)\in \M$ and for any $x\in H^{\ast}P$, $y\in H^{\ast}Q$ there exist $n,m\geq 1$ such that $z^{n}x=0$ and $z^{m}y=0$.

Now, if $E=(P,Q,\delta,\hbar)\in \mathbb{U}^{\perp}\cap \M$, we calculate
\[ \Hom(\mathbb{U},E) \simeq \mr{Cofib}\big(\Hom(T\otimes_{R} \mathbb{U},E) \to \Hom(T\otimes_{R} \Q\otimes_{R} \mathbb{U}, E) \big)[-1], \]
which is equivalent to
\[ \mr{Cofib}\big(\Hom(A,P)\oplus \Hom(A,Q)\to \Hom(A,Q)\oplus \Hom(A[1],P) \big)[-1]\simeq \mr{Fib}\big(P\oplus Q\to Q\oplus P[-1]\big), \]
where the map is given for homogeneous elements $p\in P^{n}$, $q\in Q^{n}$ by
\[ (p,q)\mapsto (\delta p-q, \hbar q-f_{0}\cdot p). \]
Since $\Hom(\mathbb{U},E)\simeq 0$, this fiber must be equivalent to $0$, which happens precisely when $\hbar\delta-f_{0}\cdot:P\to P[-1]$ is an equivalence. Now notice that
\[ (\hbar\delta -f_{0}\cdot)^{2} = (\hbar\delta)^{2} -\hbar\delta f_{0}\cdot - f_{0}\cdot\hbar\delta +f_{0}^{2}\cdot = (\hbar\delta)^{2}, \]
since the odd $A$-linear map $\hbar\delta$ anticommutes with $f_{0}\cdot$ and $f_{0}^{2}=0$; this coincides with the action of $z$ on $H^{\ast}P$.

However, we saw that this action is nilpotent on every element of $H^{\ast}P$, while on the other hand $\hbar\delta-f_{0}\cdot$ is an equivalence and so are its powers. This implies that every class vanishes, and so $P\simeq 0$.

To summarize, we have shown that if $E=(P,Q,\delta,\hbar)\in \mathbb{U}^{\perp}\cap \M$ then it must be that $P\simeq 0$, and hence
\[ E\simeq \iota Q\simeq \iota\tilde{K}E. \]
As $\pi_{\ast}\pi E\in \mathbb{U}^{\perp}\cap \M$ for any $E\in \M$, this also implies that
\[ \pi_{\ast}\pi E\simeq \iota\tilde{K}(\pi_{\ast}\pi E)\simeq \iota\tilde{K}(E). \]
In particular, if $\tilde{K}(E)\simeq 0$ then $\pi_{\ast}\pi E\simeq 0$, and so $E\in \Loc_{\M}(\mathbb{U})$ by \eqref{eq:ses}. This shows that
\[ \mr{Ker}(\tilde{K}) =\Loc_{\M}(\mathbb{U}). \]
Now we show that there is an equivalence
\[ \M/\Loc_{\M}(\mathbb{U}) \overunderset{\simeq}{\tilde{K}}{\longrightarrow}  \Ddg[A]. \]
Let $F'=(A\oplus A[2],A[2]\oplus A[4],\delta,\hbar)$ be the factorization of Example \ref{ex:5}. As $\tilde{K}F'\simeq A[1]\oplus A[4]$, and as $\iota\tilde{K}F'\simeq \pi_{\ast}\pi F'$ lies in $\M$, we see that
\[ \iota\tilde{K}F'\simeq (0,A,0,0)[1]\oplus (0,A,0,0)[4] \in \Loc_{\D}(\MF{A}{f}), \]
and so $(0,A,0,0)\in \Loc_{\D}(\MF{A}{f})$. This in turn implies that $\iota(\Ddg[A])\subseteq \Ddg[\MF{A}{f}]$, as $\iota$ is exact and preserves coproducts. The adjunction $\bar{K}_{\D}\dashv \iota$ therefore restricts to an adjunction $\tilde{K}\simeq\bar{K}_{\D}|_{\M} \dashv \iota$.

From this adjunction, as $\bar{K}_{\D}\iota\simeq \mr{Id}_{\Ddg[A]}$, we get that there is an exact sequence of stable $(\infty,1)$-categories
\[ \mr{Ker}(\tilde{K})\to \M \overset{\tilde{K}}{\longrightarrow} \Ddg[A], \]
which identifies $\Ddg[A]$ with $\M/\mr{Ker}(\tilde{K})$.

Since $\Loc_{\M}(\mathbb{U})= \mr{Ker}(\tilde{K})$ we finally get
\[ \M/\Loc_{\M}(\mathbb{U}) \simeq \Ddg[A]. \]
To prove our final equivalence, see that $\mathbb{U}$ is an $f$-acyclic object, since $\tilde{K}\mathbb{U}\simeq 0$ and so $(\tilde{K}\mathbb{U})_{f}\simeq 0$; hence $\mathbb{U}\in h_{\Ac_{f}}$. This implies that $\Loc_{\M}(\mathbb{U})\subseteq \Loc(h_{\Ac_{f}})$.

By Proposition \ref{prop:comparison}, $\tilde{K}\big(\Loc_{\M}(h_{\Ac_{f}})\big)\subseteq \Loc_{\Ddg[A]}(\Perf[A,f])$. Conversely, if $M\in \Perf[A,f]$, write $F'\otimes_{A} M$ for the factorization obtained from $F'$ by applying $\_\otimes_{A}M$ to its components. We have $\tilde{K}(h_{F'\otimes_{A} M})\simeq M[1]\oplus M[4]$, so that $F'\otimes_{A}M\in \Ac_{f}$ and $M$ is a retract of an object in the image of $h_{\Ac_{f}}$ under $\tilde{K}$. Therefore
\[ \Loc_{\Ddg[A]}(\tilde{K}(h_{\Ac_{f}})) \simeq \Loc_{\Ddg[A]}(\Perf[A,f]). \]
Since $\tilde{K}:\M\to \Ddg[A]$ is a localization whose kernel $\Loc_{\M}(\mathbb{U})$ is contained in $\Loc(h_{\Ac_{f}})$, this finally implies, by Corollary \ref{cor:regularvanishes}, that
\[ \Ddg[\MF{A}{f}]/\Loc(h_{\Ac_{f}}) \overunderset{\simeq}{\tilde{K}}{\longrightarrow} \Ddg[A]/\Loc(\Perf[A,f]). \qedhere \]
\end{proof}
\begin{cor}\label{cor:main}
The equivalence of Theorem \ref{thm:orlov} restricts to an equivalence
\[ \xymatrix{ \Big(\frac{\Perfdg[\MF{A}{f}]}{\thk(h_{\Ac_{f}})}\Big)^{\sharp} \ar[r]^{\simeq} & \Sing[A,f]. } \]
\end{cor}
\begin{proof}
We pass to compact objects on both sides of the equivalence. As $\Loc(h_{\Ac_{f}})$ is generated by a set of compact objects of the compactly generated category $\Ddg[\MF{A}{f}]$, the Thomason--Neeman localization theorem \cite[Theorem 2.1]{neeman1992} gives
 \[ \Big(\frac{\Ddg[\MF{A}{f}]}{\Loc(h_{\Ac_{f}})} \Big)^{\omega} \simeq \Big(\frac{\Perfdg[\MF{A}{f}]}{\thk(h_{\Ac_{f}})}\Big)^{\sharp}, \]
 while for the right-hand side it gives
 \[ \Big(\frac{\Ddg[A]}{\Loc(\Perf[A,f])}\Big)^{\omega} \simeq \Big(\frac{\Perf[A]}{\thk(\Perf[A,f])} \Big)^{\sharp}, \]
which by definition is $\Sing[A,f]$.
\end{proof}
\hypersetup{linkcolor=red}
\bibliographystyle{alpha}
\bibliography{spmf}
\end{document}